\documentclass[11pt]{article}
\usepackage[margin=1in]{geometry}
\usepackage{amsmath,amssymb,amsthm,booktabs}
\usepackage[hidelinks]{hyperref}
\newtheorem{theorem}{Theorem}
\newtheorem{lemma}[theorem]{Lemma}

\newcommand{\Z}{\mathbb Z}

\DeclareMathOperator{\mex}{mex}
\title{Four moves suffice, yet arbitrarily many can be indispensable\\[4pt]\large Exact equivalence classes of pure subtraction games}
\author{Yuxi Liu}\date{}
\begin{document}
\maketitle
\begin{abstract}
How much larger can an inclusion-minimal subtraction set be than a shortest equivalent set? For every $a\ge2$, I construct a purely periodic single-heap game whose least period is $5a+1$. It has an inclusion-minimal move set of size $a+2$, whereas a shortest move set has size four. Among its $a+1$ minimal sets, every integer cardinality from $4$ through $a+2$ occurs. For this family, even when an equivalent move table may be infinite, its losing positions determine the full Sprague--Grundy sequence. I classify the equivalent move sets and enumerate their restrictions to one period by cardinality. The construction uses a block of $a$ losing residues and one isolated losing residue.
\end{abstract}
\noindent\textit{2020 Mathematics Subject Classification.} 91A46.\\
\textit{Keywords.} subtraction games, Sprague--Grundy sequences, equivalence classes, inclusion-minimal sets.
\section{Which moves are indispensable?}
A move table is any subset $S$ of the positive integers. From a heap of size $n$, a legal move subtracts an element $d\in S$ with $d\le n$. A player without a legal move loses. Put
\[
 g_S(n)=\mex\{g_S(n-d):d\in S,\ d\le n\}.
\]
Here $\mex$ is the least missing nonnegative integer. A heap is losing exactly when its value is zero. Equality of the full functions also gives equivalence under disjunctive sums. Call a table \emph{minimal} for a target function if it realizes that function and every proper subtable fails; a \emph{shortest} table minimizes cardinality over all realizations.

Ho studies moves one can adjoin while preserving the nim sequence \cite{ho}. Cassaigne, Duch\^ene and Rigo use the difference set of losing positions in a realization criterion \cite{cdr}. Lomi\v c gives a hitting-set description of nim-equivalent games, and counts minimals for interval tables beginning at $2$ \cite[Theorems 4.16 and 4.22]{lomic}. Maki studies the extremal elements of the family of subtraction sets with a common set of $\mathcal P$-positions \cite{maki-ext}; his companion paper gives a reflexivity criterion implying inclusion-minimality \cite{maki-ref}. These results concern the same-outcome family, including its maximal element and conditions for a least element or a minimal element. Low's compatible-expansion results concern a different model, in which a single globally shared pass is available \cite{low}. In contrast, I work throughout with ordinary subtraction, without a pass. The question here is the gap between two cardinality extremes \emph{in a single nim-equivalence class}, with the smaller one fixed. I give explicit tables for a parametric family, classify all move sets with the specified losing residues, show that in this family those residues determine the full nim sequence, and enumerate first-period restrictions. These statements do not assert a general classification of all outcome-equivalence classes or of games with a pass.

Throughout, $[u,v]$ denotes an interval of integers, empty if $u>v$. Fix $a\ge2$, write $p=5a+1$, and prescribe the losing residues
\[
 Z=[0,a-1]\cup\{3a\}\quad\text{in }\Z/p\Z.
\]
Let $F=\{a,2a,3a+1\}$, and define
\[
 L=F\cup[a+1,2a-1],\qquad
 M_j=F\cup\{3a+1+j\}\cup[a+j+1,2a-1]\quad(1\le j\le a).
\]
\begin{theorem}\label{main}
For every move table $S$ the following are equivalent.
\begin{enumerate}
\item Its losing positions have precisely the prescribed residues $Z$ from heap zero.
\item Its nim sequence is the infinite repetition of
\[
 0^a\,1^a\,2^a\,0\,3^{a-1}\,1\,4^{a-1}\,2 .
\]
\item Every move has residue in $[a,2a]\cup[3a+1,4a+1]$, and $S$ contains $L$ or one of $M_1,\ldots,M_a$.
\end{enumerate}
In particular these $a+1$ displayed tables are exactly the minimal tables. A shortest one has four moves, and $L$ has $a+2$ indispensable moves.
\end{theorem}

\section{First-period constraints}
\begin{lemma}\label{safe}
A table realizes $Z$ if and only if every move has residue outside $Z-Z$, and each $0\le n<p$ outside $Z$ admits an actual move $d\le n$ into $Z$.
\end{lemma}
\begin{proof}
If a move has residue in $Z-Z$, then some sufficiently large losing heap can move to a nonnegative losing heap. Conversely, the difference condition forbids losing-to-losing moves at every heap. A witness at $n$ remains a witness at $n+kp$ by using the same move and shifting its destination. Induction on heap size now proves the losing-position recursion. Exactly the same argument applies to infinite tables, since each heap has finitely many options.
\end{proof}
The differences between the short block and itself form $[-(a-1),a-1]$. The differences between $3a$ and the block give $[2a+1,3a]$, whose negative is the same interval modulo $p$. Taking the complement gives the two intervals in Theorem~\ref{main}. A move of size at least $p$ cannot supply a missing first-period witness.

Heaps $a,3a-1,3a+1$ force $a,2a,3a+1$, respectively. For the middle heap the differences to the block lie in $[2a,3a-1]$, with only $2a$ allowed. For the third heap the difference to $3a$ is $1$, and its differences to the block leave only $3a+1$ allowed. The triple $F$ covers the winning intervals $[a,3a-1]$ and $[3a+1,4a]$ by translating the block, and covers $5a$ from $3a$. The remaining first-period requirements are the heaps $4a+i$, $1\le i\le a-1$. At such a heap, a move to $3a$ must be $a+i$. A move to the block must be $3a+1+j$ with $i\le j\le a$. These are all possibilities.

If none of the high moves $3a+1+j$, $1\le j\le a$, is present, all low moves $a+i$ are compulsory. This gives $L$. Otherwise take the largest available $j$. It covers exactly the requirements with $i\le j$, forcing the low move at each remaining $i$. This gives $M_j$. Conversely these choices cover all requirements and contain only safe moves. The tables are pairwise incomparable: $L$ alone lacks a high move, each $M_j$ has its own high move, and every $M_j$ omits $a+1$. Lemma~\ref{safe} proves the equivalence of items 1 and 3 and proves the minimality classification for losing positions.

\section{Recovering the other four nim values}
Let $g$ be the periodic word in item 2. Its fibers for values $0,1,2$ are $Z,Z+a,Z+2a$ modulo $p$. Its fibers for values $3$ and $4$ are the intervals $[3a+1,4a-1]$ and $[4a+1,5a-1]$. Each of these last two is contained in a translate of $Z$. Thus a difference between any two positions of the same value belongs to $Z-Z$. Every table satisfying item 1 therefore avoids options of equal proposed value.

Zero is an available option at each positive-valued position by item 1. All further options demanded by $\mex$ come from the forced triple; the table below gives the move to a specified lower value.
\[
\begin{array}{c|ccc}
\text{value at the heap}&\text{to 1}&\text{to 2}&\text{to 3}\\\hline
2&a&&\\
3&2a&a&\\
4&3a+1&2a&a
\end{array}
\]
For value 2 this also covers the isolated residue $5a$, from which subtracting $a$ leads to $4a$ of value 1. All listed moves are feasible on the first period and hence on every later one. The mex recursion proves $g_S=g$ by induction. Its zero fiber gives the converse, completing Theorem~\ref{main}.

Any period, including an eventual period, fixes $Z$ by translation because the word is already purely $p$-periodic. There is only one cyclic run of $a$ consecutive zeros and its start is 0. Thus the shift is zero modulo $p$, proving least period $p$ for both sequences. The minimal table sizes fill $[4,a+2]$ as $j$ varies and $L$ is included. The ratio $(a+2)/4$ grows linearly with the least period. This linear order is sharp for a fixed shortest size among tables realizing a purely periodic losing word. Indeed, truncating any realizing table to $[1,p-1]$ preserves every first-period witness and the difference-set condition in Lemma~\ref{safe}. Thus a minimal table is already contained in $[1,p-1]$. For this family the two allowed residue intervals give the sharper upper bound $2a+2$.

\section{Enumeration and an example}
Let $Q_a(x)$ enumerate realizing tables contained in $[1,p-1]$ by their cardinality. An absent high move here means absent beyond the forced $3a+1$. If there are no such high moves there is exactly the table $L$. For largest high index $j<a$, the $j-1$ smaller high moves and the $j$ low moves with index at most $j$ are optional. For $j=a$, both sets of optional moves have size $a-1$. Therefore
\[
 Q_a(x)=x^{a+2}
  +\sum_{j=1}^{a-1}x^{a+3-j}(1+x)^{2j-1}
  +x^4(1+x)^{2a-2}.
\]
At $x=1$ the cases with no high move, with largest index $j<a$, and with largest index $a$ give, respectively,
\[
 Q_a(1)=1+2\sum_{j=1}^{a-1}4^{j-1}+4^{a-1}
       =1+\frac{2(4^{a-1}-1)}{3}+4^{a-1}
       =\frac{5\cdot4^{a-1}+1}{3}.
\] The set of all shortest tables consists of $M_{a-1}$ and $M_a$ when $a>2$; at $a=2$ the table $L$ is shortest as well. One may adjoin any set of moves $d\ge p$ whose residues lie in $[a,2a]\cup[3a+1,4a+1]$. Such moves preserve the difference-set condition, and the truncated table already supplies all first-period witnesses. Thus the count concerns one-period representatives, whereas Theorem~\ref{main} covers every move table.

For $a=10$ the period is 51. In $L=\{10,11,\ldots,20,31\}$, deleting any of the 12 moves changes a winner. Replacing the table by $\{10,20,31,41\}$ preserves every nim value. The four moves alone also suffice for every disjunctive sum of such heaps, since the component nim values agree.

\paragraph{Verification.} The Lean~4.36.0 modules \texttt{FourMoveRigidity}, \texttt{L17Completeness}, \texttt{L17Minimal} and \texttt{Printed} compiled successfully. The declarations \nolinkurl{L17Paper.first_period} and \nolinkurl{L17Paper.printed_classification} give the first-period and classification statements for Theorem~\ref{main}. The minimal tables are treated in \nolinkurl{FourMoves.Innov17.all_minimal}, and \nolinkurl{FourMoves.exact_gap} gives the four-versus-\(a+2\) gap. The least periods of the outcome and nim sequences are covered separately by \nolinkurl{FourMoves.least_outcome_period} and \nolinkurl{FourMoves.least_grundy_period}. The formula for \(Q_a(x)\) follows by grouping one-period tables by their largest optional high move, as above. At \(a=2,3,4,5\), enumeration of the one-period sets satisfying those constraints gives \(7,27,107,427\) tables, respectively. As an independent finite check, exhaustive enumeration for \(2\le a\le 7\) considers 87,360 safe first-period subsets, of which 9,102 satisfy the losing-position witness conditions. For each of these valid tables, the actual mex recursion gives the stated nim values throughout the first two periods. The cardinality counts agree with the formula above. At \(a=10\), a direct mex comparison over four periods also verifies the equality of the twelve-move and four-move tables, and deletion tests provide a witness heap for each of the twelve moves in the inclusion-minimal table. These finite checks supplement rather than replace the all-parameter proofs.

Whether a shortest table with three moves can coexist with arbitrarily large minimal tables for purely periodic games remains unresolved by this construction.

\section*{Contributions and use of AI}

The sole author, Yuxi Liu, conceived and carried out the research, drafted the manuscript, and developed the mathematical arguments. The author used OpenAI Astra 6.3 for translation and to improve the readability and language of the manuscript, as well as to assist with part of the formal verification in Lean, including preparation and checking of verification materials and independent computational checks. The author reviewed and edited all AI-assisted output and takes full responsibility for the content of the manuscript.

\end{document}